\documentclass[a4paper, 11pt]{article}

\usepackage{amsmath}
\usepackage{amssymb}
\usepackage{amsthm}
\usepackage{amsfonts}
\usepackage{mathtools}
\usepackage{ascmac}
\usepackage{spalign}
\usepackage{fancybox} 
\usepackage[mathscr]{eucal}
\usepackage{footnpag}
\usepackage{siunitx}
\usepackage{multicol}
\usepackage{bbm}
\usepackage{framed}
\usepackage{here}

\usepackage{graphicx}
\usepackage{color}
\usepackage{wrapfig}
\usepackage{float}

\theoremstyle{plain}
\newtheorem{theorem}{Theorem}[section]
\newtheorem*{theorem*}{Theorem}
\newtheorem{lemma}{Lemma}[section]
\newtheorem*{lemma*}{Lemma}
\newtheorem{proposition}{Proposition}[section]
\newtheorem*{proposition*}{Proposition}
\newtheorem{corollary}{Corollary}[section]
\newtheorem*{corollary*}{Corollary}

\theoremstyle{definition}
\newtheorem{definition}{Definition}[section]
\newtheorem*{definition*}{Definition}

\theoremstyle{remark}
\newtheorem{remark}{Remark}[section]
\newtheorem*{remark*}{Remark}

\newcommand{\Kf}{\operatorname{Kf}}
\newcommand{\tr}{\operatorname{tr}}
\newcommand{\Spec}{\operatorname{Spec}}

\title{The Smallest Kirchhoff Indices of Graphs Obtained
from Complete Graphs by Edge Deletion}

\author{
Shunya Tamura\thanks{
Corresponding author. 
Okegawa City Okegawa West Junior High School, 
Saitama, 363-0027, Japan, 
e-mail: shunya.tamura059@gmail.com
}
\and
Jos\'e Luis Palacios\thanks{
Electrical and Computer Engineering Department, 
The University of New Mexico, 
Albuquerque, NM 87131, USA, 
e-mail: jpalacios@unm.edu
}
}

\date{}

\begin{document}
\maketitle
\begin{abstract}
We study the ordering of the Kirchhoff index for graphs
obtained by deleting edges from the complete graph $K_n$.
For $p\geq6$ and $n\geq\max\{13,2p\}$, we determine
the nine smallest distinct Kirchhoff indices among graphs
obtained by deleting exactly $p$ edges, and characterize
the deletion graph attaining each value up to isomorphism.
The proof combines a classification of deletion graphs
with small interaction numbers and a spectral stability
bound that excludes all remaining cases.
We also show that the gaps between consecutive values
in this ranking depend only on $n$, not on $p$.
Furthermore, we determine the ten smallest Kirchhoff
indices among all connected graphs on $n\geq8$ vertices.
In particular, the tenth position is attained uniquely
by $K_n-4K_2$, extending the previously known
nine-position ordering for $n\geq11$.
\end{abstract}



\section{Introduction}
\label{sec:introduction}

For a connected graph $G$, the Kirchhoff index $\Kf(G)$ is the
sum of the effective resistances over all unordered pairs
of vertices. It can also be expressed in terms of the
nonzero Laplacian eigenvalues of $G$
\cite{GutmanMohar1996,Bapat2010}. Besides finding extremal
graphs, one may ask for the next smallest or largest values
of this index in a given graph class.

Das, Xu and Gutman \cite[Theorem~3.4]{DasXuGutman2012}
determined the nine smallest Kirchhoff indices among
connected graphs of order $n\geq11$. Their ordering was
recalled by Xu, Das and Zhang
\cite[Theorem~3.1]{XuDasZhang2016}, who also studied
the effect of deleting a fixed number of edges from
the complete graph. Related extremal questions for graphs
of diameter $2$ were considered by Palacios
\cite{Palacios2015}. More recently, bounds for resistance
distances and the Kirchhoff index in forbidden-subgraph
classes were studied in \cite{BuHuangZhou2025,ChenQiu2026},
while formulas for blow-up graph constructions were obtained
in \cite{SunYangXu2025,LiuLiYouHuaChen2026}.

For an edge set $F\subseteq E(K_n)$, write $K_n-F$ for the
graph obtained by removing the edges in $F$, and put
$H_F=(V(F),F)$, where $V(F)$ consists of their endpoints.
We call $H_F$ the \emph{deletion graph}. When $|F|=p$,
the Kirchhoff index depends not only on $p$ but also on
the arrangement of the deleted edges. For particular
deletion patterns, resistance formulas can be obtained
from their structure or symmetry
\cite{Chair2012,Tamura2026a,TamuraTanaka2026}.

Xu, Das and Zhang \cite{XuDasZhang2016} proved that,
for $2\leq p\leq\lfloor n/2\rfloor$, the minimum of
$\Kf(K_n-F)$ is attained precisely when $H_F$ is a matching
$pK_2$. Tamura \cite{Tamura2026} subsequently used the
edge-defect matrix to obtain spectral formulas and a
stability identity for arbitrary deletion sets. In the
same work, for $p\geq2$ and $n\geq\max\{4,2p-1\}$,
the minimum among non-matching deletion graphs was shown
to be attained uniquely by $P_3\cup(p-2)K_2$.
Thus the first two positions for fixed $p$, when a
matching is possible, were already known.

We determine the third through ninth positions for fixed $p$
and show that no other deletion graph intervenes.
The proof uses the interaction number, which counts pairs
of deleted edges having a common endpoint. After classifying
the graphs with interaction number at most $3$, we compare
their Kirchhoff indices and use the stability bound from
\cite{Tamura2026} to exclude the remaining cases.

The same nine deletion graphs also appear, in the same
order, in the spanning-tree ranking obtained in
\cite{TamuraPalacios2026}.

For the statement of the result, put
\[
M_{n,p}=n-1+\frac{2p}{n-2},
\]
and define
\[
\begin{aligned}
\delta_n&=\frac{2n}{(n-1)(n-2)(n-3)},\\
\alpha_n&=\frac{4n}{(n-2)(n^2-4n+2)},\\
\gamma_n&=\frac{6}{(n-3)(n-2)},\\
\beta_n&=\frac{2n(3n^2-12n+10)}
{(n-2)(n^2-5n+5)(n^2-3n+1)},\\
\kappa_n&=\frac{6n}{(n-4)(n-2)(n-1)}.
\end{aligned}
\]

\begin{theorem}
\label{thm:main}
Let $p\geq6$ and $n\geq\max\{13,2p\}$. Among all graphs
$K_n-F$ with $F\subseteq E(K_n)$ and $|F|=p$, let
$\mathcal{K}_1(n,p),\ldots,\mathcal{K}_9(n,p)$ denote the first
nine smallest distinct Kirchhoff indices, in increasing order.
These values and the corresponding deletion graphs are
given in the following table:
\[
\begin{array}{c|c|l}
j & \mathcal{K}_j(n,p)-M_{n,p} & H_F\\ \hline
1&0&pK_2\\
2&\delta_n&P_3\cup(p-2)K_2\\
3&2\delta_n&2P_3\cup(p-4)K_2\\
4&\alpha_n&P_4\cup(p-3)K_2\\
5&\gamma_n&K_3\cup(p-3)K_2\\
6&3\delta_n&3P_3\cup(p-6)K_2\\
7&\alpha_n+\delta_n&P_4\cup P_3\cup(p-5)K_2\\
8&\beta_n&P_5\cup(p-4)K_2\\
9&\kappa_n&K_{1,3}\cup(p-3)K_2
\end{array}
\]
In particular,
$\mathcal{K}_1(n,p)<\cdots<\mathcal{K}_9(n,p)$,
and for each $j$ the equality
$\Kf(K_n-F)=\mathcal{K}_j(n,p)$ holds if and only if
$H_F$ is isomorphic to the graph in row $j$.
\end{theorem}

\begin{figure}[htbp]
\centering
\includegraphics[width=\textwidth]{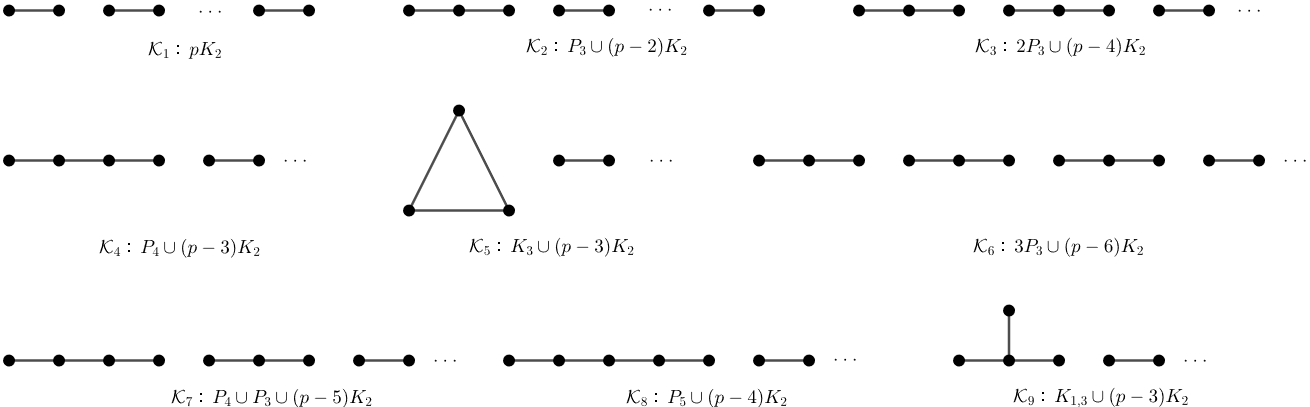}
\caption{The nine deletion graphs in Theorem~\ref{thm:main}.}
\label{fig:nine-deletion-graphs}
\end{figure}

The consecutive gaps in Theorem~\ref{thm:main} depend only on
$n$ and are independent of $p$. The gap between the first
two values was previously obtained in
\cite[Corollary~6.5]{Tamura2026}.

The same approach also gives a ranking without fixing the
number of deleted edges. It extends the nine-position
ordering of \cite{DasXuGutman2012} to the tenth position
and lowers the required order from $n\geq11$ to $n\geq8$.

\begin{theorem}
\label{thm:global}
Let $n\geq8$. Among all connected graphs on $n$ vertices,
the first ten smallest Kirchhoff indices are attained,
up to isomorphism, by the following graphs in strictly
increasing order:
\[
\begin{aligned}
&K_n,\quad K_n-K_2,\quad K_n-2K_2,\quad K_n-P_3,
\quad K_n-3K_2,\\
&K_n-(P_3\cup K_2),\quad K_n-P_4,\quad K_n-K_3,
\quad K_n-K_{1,3},\quad K_n-4K_2.
\end{aligned}
\]
Each position is unique up to graph isomorphism.
\end{theorem}

Section \ref{sec:preliminaries} recalls the spectral tools
used in the proofs. Section \ref{sec:proof-main} establishes
both rankings, and Section \ref{sec:conclusion} discusses
further ordering problems.

\section{Preliminaries}
\label{sec:preliminaries}

Throughout, all graphs are finite, simple, and undirected.
We recall the spectral formulas for the Kirchhoff index
and the edge-defect matrix, and then introduce the quantities
used to compare deletion graphs.

\subsection{Kirchhoff index and Laplacian spectrum}

For a graph $G$, let $A(G)$ and $D(G)$ denote its
adjacency matrix and degree matrix, respectively.
The Laplacian matrix is $L(G)=D(G)-A(G)$.

Suppose that $G$ is connected and has $n$ vertices.
Let $L(G)^+$ be the Moore--Penrose inverse of $L(G)$,
and let ${\bf e}_x$ denote the standard basis vector
corresponding to $x\in V(G)$.
The effective resistance between distinct vertices
$x,y\in V(G)$ is
\[
R_G(x,y)
=({\bf e}_x-{\bf e}_y)^T
L(G)^+({\bf e}_x-{\bf e}_y).
\]
This is the resistance distance introduced by
Klein and Randi\'c \cite{KleinRandic1993}.

The Kirchhoff index of $G$ is
\[
\Kf(G)
=\sum_{\{x,y\}\subseteq V(G)}R_G(x,y).
\]
If the Laplacian eigenvalues of $G$ are
$0=\mu_1<\mu_2\leq\cdots\leq\mu_n$, then
\[
\Kf(G)=n\sum_{i=2}^{n}\frac{1}{\mu_i}.
\]
We refer to \cite{GutmanMohar1996,Bapat2010}
for this spectral representation and related results.

\subsection{Deletion graphs and edge-defect matrices}

Let $n\geq3$, and let
$F=\{e_1,\ldots,e_p\}\subseteq E(K_n)$
be a set of $p$ deleted edges.
We write $G=K_n-F$ and assume that $G$ is connected.
The deletion graph corresponding to $F$ is
\[
H_F=(V(F),F),
\qquad
V(F)=\bigcup_{e\in F}e.
\]
Thus, $H_F$ has no isolated vertices.

Choose an arbitrary orientation
$e_\alpha=(u_\alpha,v_\alpha)$
for each deleted edge, and put
\[
{\bf b}_\alpha
={\bf e}_{u_\alpha}-{\bf e}_{v_\alpha},
\qquad
B=
\begin{pmatrix}
{\bf b}_1&\cdots&{\bf b}_p
\end{pmatrix}.
\]

\begin{definition}
The matrix $Q=Q_F=B^TB$ is called the
\emph{edge-defect matrix} of $F$.
\end{definition}

The diagonal entries of $Q$ are all equal to $2$.
For $\alpha\ne\beta$, we have
\[
Q_{\alpha\beta}
=
\begin{cases}
0, & e_\alpha\cap e_\beta=\varnothing,\\
\pm1, & |e_\alpha\cap e_\beta|=1.
\end{cases}
\]
The signs depend on the chosen orientations,
but the eigenvalues of $Q$ do not
\cite{Tamura2026}. In particular, $\tr Q=2p$.

The following relation between the edge-defect matrix
and the Laplacian spectrum of the deletion graph
was established in \cite[Lemma~2.9]{Tamura2026}.

\begin{lemma}
\label{lem:defect-spectrum}
Suppose that $H_F$ has $q$ vertices, $p$ edges,
and $c$ connected components.
Let $\lambda_1,\ldots,\lambda_{q-c}$ be its
positive Laplacian eigenvalues, counted with
multiplicities.
Then the eigenvalues of $Q$ are
\[
\lambda_1,\ldots,\lambda_{q-c},
\qquad
\underbrace{0,\ldots,0}_{p-q+c\text{ times}}.
\]
\end{lemma}

Write $\theta_1,\ldots,\theta_p$ for the eigenvalues
of $Q$, including zeros.
Since $K_n-F$ is connected, these eigenvalues satisfy
$0\leq\theta_\alpha<n$ for every $\alpha$
\cite[Lemma~2.7]{Tamura2026}.

We use the following formula from
\cite[Theorem~4.1]{Tamura2026}.

\begin{theorem}
\label{thm:defect-Kf}
If $K_n-F$ is connected, then
\[
\Kf(K_n-F)
=n-1+\sum_{\alpha=1}^{p}
\frac{\theta_\alpha}{n-\theta_\alpha}.
\]
\end{theorem}

By Lemma \ref{lem:defect-spectrum}, this can also
be expressed in terms of the positive Laplacian
eigenvalues of $H_F$:
\[
\Kf(K_n-F)
=n-1+\sum_{j=1}^{q-c}
\frac{\lambda_j}{n-\lambda_j}.
\]
We will use this form to calculate the Kirchhoff
indices of the deletion graphs in Section
\ref{sec:proof-main}.

Finally, the edge connectivity of $K_n$ is $n-1$,
so $K_n-F$ is connected whenever $p<n-1$.
In particular, the hypotheses of Theorem~\ref{thm:main}
imply $p\leq n/2<n-1$, and hence connectivity is automatic.

\subsection{Stability formula}

The following identity, obtained in
\cite[Theorem~5.1]{Tamura2026},
measures the excess of the Kirchhoff index
over the matching-deletion bound.

\begin{theorem}
\label{thm:stability}
Let $n\geq3$, and suppose that $K_n-F$ is connected.
Then
\[
\Kf(K_n-F)
=n-1+\frac{2p}{n-2}
+\frac{n}{(n-2)^2}
\sum_{\alpha=1}^{p}
\frac{(\theta_\alpha-2)^2}{n-\theta_\alpha}.
\]
\end{theorem}

Since $0\leq\theta_\alpha<n$, the correction term
is nonnegative. Consequently,
\[
\Kf(K_n-F)\geq n-1+\frac{2p}{n-2},
\]
with equality if and only if
$H_F\cong pK_2$
\cite[Corollary~5.2]{Tamura2026}.

For later use, put
\[
M_{n,p}=n-1+\frac{2p}{n-2}.
\]
When $n\geq2p$, this is the Kirchhoff index
of $K_n-pK_2$. We use $M_{n,p}$ as a reference
value when comparing graphs with the same
number of deleted edges.

\subsection{Excess and interaction number}

Let $H$ be a simple graph that can be embedded
in $K_n$, and assume that $K_n-H$ is connected.
Here, $K_n-H$ means the graph obtained by
deleting the edges of a copy of $H$ from $K_n$.
Its isomorphism type is independent of the embedding.

\begin{definition}
The \emph{excess} of $H$ is
\[
\mathcal{E}_n(H)
=\Kf(K_n-H)-M_{n,|E(H)|}.
\]
\end{definition}

If $\lambda_1,\ldots,\lambda_r$ are the positive
Laplacian eigenvalues of $H$, then
Theorem \ref{thm:defect-Kf} gives
\[
\mathcal{E}_n(H)
=\sum_{j=1}^{r}\frac{\lambda_j}{n-\lambda_j}
-\frac{2|E(H)|}{n-2}.
\]

The excess is additive over disjoint unions.

\begin{proposition}
\label{prop:excess-additive}
Let $H_1$ and $H_2$ be vertex-disjoint graphs,
and suppose that $K_n-(H_1\cup H_2)$ is connected.
Then
\[
\mathcal{E}_n(H_1\cup H_2)
=\mathcal{E}_n(H_1)+\mathcal{E}_n(H_2).
\]
\end{proposition}

\begin{proof}
The graphs $K_n-H_1$ and $K_n-H_2$ are connected,
since both contain $K_n-(H_1\cup H_2)$.
The positive Laplacian spectrum of $H_1\cup H_2$
is the union, with multiplicities, of the positive
Laplacian spectra of $H_1$ and $H_2$.
Moreover,
$|E(H_1\cup H_2)|=|E(H_1)|+|E(H_2)|$.
The result follows from the spectral expression
for $\mathcal{E}_n(H)$.
\end{proof}

Since the only positive Laplacian eigenvalue
of $K_2$ is $2$, we have
$\mathcal{E}_n(K_2)=0$.
Thus, in a disjoint union, only connected
components with at least two edges contribute
to the excess.

We next measure the interaction between deleted edges.

\begin{definition}
For a simple graph $H$, define
\[
a(H)=\sum_{v\in V(H)}\binom{d_H(v)}{2}.
\]
For a deleted edge set $F$, we write
$a(F)=a(H_F)$ and call this quantity
the \emph{interaction number} of $F$.
\end{definition}

The interaction number counts unordered pairs
of deleted edges sharing a common endpoint.
In particular, $a(F)=0$ if and only if
$F$ is a matching. It is also additive over
disjoint unions:
\[
a(H_1\cup H_2)=a(H_1)+a(H_2).
\]
Clearly, $a(K_2)=0$.

The interaction number is related to the
edge-defect matrix by the following identity,
proved in \cite[Lemma~5.3]{Tamura2026}.

\begin{lemma}
\label{lem:interaction-trace}
Let $A=Q-2I_p$. Then
\[
\tr(A^2)=2a(F).
\]
\end{lemma}

Combining this identity with the stability
formula gives a lower bound depending only
on the interaction number. This bound was
established in \cite[Corollary~5.4]{Tamura2026};
we include its short derivation for completeness.

\begin{lemma}
\label{lem:interaction-lower-bound}
Suppose that $K_n-F$ is connected. Then
\[
\mathcal{E}_n(H_F)
\geq\frac{2a(F)}{(n-2)^2}.
\]
\end{lemma}

\begin{proof}
By Theorem \ref{thm:stability},
\[
\mathcal{E}_n(H_F)
=\frac{n}{(n-2)^2}
\sum_{\alpha=1}^{p}
\frac{(\theta_\alpha-2)^2}{n-\theta_\alpha}.
\]
Since $0\leq\theta_\alpha<n$, we have
$n/(n-\theta_\alpha)\geq1$.
Therefore,
\[
\begin{aligned}
\mathcal{E}_n(H_F)
&\geq\frac{1}{(n-2)^2}
\sum_{\alpha=1}^{p}(\theta_\alpha-2)^2\\
&=\frac{\tr(A^2)}{(n-2)^2}\\
&=\frac{2a(F)}{(n-2)^2},
\end{aligned}
\]
where the last equality follows from
Lemma \ref{lem:interaction-trace}.
\end{proof}

In particular, if $a(F)\geq4$, then
$\mathcal{E}_n(H_F)\geq8/(n-2)^2$.
This estimate will be used in Section
\ref{sec:proof-main} to exclude deletion
graphs with interaction number at least $4$
from the first nine positions.

\section{Proofs of the main results}
\label{sec:proof-main}

We classify deletion graphs with small interaction numbers and
compute their Kirchhoff indices. A lower bound then excludes all
other deletion graphs from the first nine positions when the number
of deleted edges is fixed. Finally, we compare graphs with different
numbers of deleted edges.

\subsection{Classification for $a(F)=0,1,2,3$}
\label{subsec:classification}

We begin with the connected components of a deletion graph.

\begin{lemma}
\label{lem:small-interaction-components}
Let $C$ be a connected simple graph with at least two edges.
Then
\begin{enumerate}
\item if $a(C)=1$, then $C\cong P_3$;
\item if $a(C)=2$, then $C\cong P_4$;
\item if $a(C)=3$, then $C\cong K_3$, $P_5$, or $K_{1,3}$.
\end{enumerate}
\end{lemma}

\begin{proof}
If $a(C)\leq3$, then $\Delta(C)\leq3$, since a vertex of
degree at least $4$ contributes at least $6$ to $a(C)$.
If $\Delta(C)=3$, equality $a(C)=3$ forces exactly one vertex
of degree $3$, with all other vertices of degree at most $1$.
Connectivity then gives $C\cong K_{1,3}$.

If $\Delta(C)\leq2$, the connected graph $C$ is a path or a cycle.
For $k\geq3$, we have $a(P_k)=k-2$ and $a(C_k)=k$.
These formulas give $P_3$, $P_4$, and $P_5$ for interaction
numbers $1$, $2$, and $3$, respectively, and $C_3\cong K_3$
for interaction number $3$.
\end{proof}

Since the interaction number is additive over connected components,
the lemma gives the complete classification for $a(F)\leq3$.

\begin{proposition}
\label{prop:small-interaction-classification}
Let $H_F$ have $p\geq1$ edges. In the following list,
any expression containing a negative coefficient of $K_2$
is omitted. Then
\begin{enumerate}
\item $a(F)=0$ if and only if $H_F\cong pK_2$;
\item $a(F)=1$ if and only if
$H_F\cong P_3\cup(p-2)K_2$;
\item $a(F)=2$ if and only if $H_F$ is isomorphic to
\[
2P_3\cup(p-4)K_2\quad\text{or}\quad P_4\cup(p-3)K_2;
\]
\item $a(F)=3$ if and only if $H_F$ is isomorphic to one of
\[
\begin{aligned}
&K_3\cup(p-3)K_2,\qquad 3P_3\cup(p-6)K_2,\\
&P_4\cup P_3\cup(p-5)K_2,\qquad P_5\cup(p-4)K_2,\qquad K_{1,3}\cup(p-3)K_2.
\end{aligned}
\]
\end{enumerate}
\end{proposition}

\begin{proof}
Let $C_1,\ldots,C_s$ be the connected components of $H_F$.
Because $H_F$ has no isolated vertices, a component with
$a(C_i)=0$ must be $K_2$. Every other component is described
by Lemma \ref{lem:small-interaction-components}.

By additivity, $a(F)=\sum_{i=1}^s a(C_i)$.
The positive contributions can be partitioned as $1$ for
$a(F)=1$; as $2$ or $1+1$ for $a(F)=2$; and as $3$,
$2+1$, or $1+1+1$ for $a(F)=3$.
Applying the lemma to these partitions and filling the remaining
edges with copies of $K_2$ gives precisely the listed graphs.
Conversely, each listed graph has the stated interaction number,
by additivity and the values in the lemma.
\end{proof}

\subsection{Kirchhoff indices of the candidates}
\label{subsec:candidate-values}

By Proposition \ref{prop:excess-additive}, the excess of a
deletion graph is the sum of the excesses of its connected
components, and $\mathcal{E}_n(K_2)=0$.
Thus only five connected graphs need to be considered.
Write
\[
\begin{aligned}
\delta_n&=\mathcal{E}_n(P_3), &
\alpha_n&=\mathcal{E}_n(P_4), &
\gamma_n&=\mathcal{E}_n(K_3),\\
\beta_n&=\mathcal{E}_n(P_5), &
\kappa_n&=\mathcal{E}_n(K_{1,3}).
\end{aligned}
\]

\begin{proposition}
\label{prop:basic-excesses}
For $n\geq5$,
\[
\begin{aligned}
\delta_n&=\frac{2n}{(n-1)(n-2)(n-3)},\\
\alpha_n&=\frac{4n}{(n-2)(n^2-4n+2)},\\
\gamma_n&=\frac{6}{(n-3)(n-2)},\\
\beta_n&=\frac{2n(3n^2-12n+10)}
{(n-2)(n^2-5n+5)(n^2-3n+1)},\\
\kappa_n&=\frac{6n}{(n-4)(n-2)(n-1)}.
\end{aligned}
\]
\end{proposition}

\begin{proof}
For a graph $H$, let $\Spec_+(H)$ denote the
multiset of its positive Laplacian eigenvalues.
These spectra are
\[
\begin{aligned}
\Spec_+(P_3)&=\{1,3\},\\
\Spec_+(P_4)&=\{2-\sqrt{2},2,2+\sqrt{2}\},\\
\Spec_+(K_3)&=\{3,3\},\\
\Spec_+(P_5)&=\left\{
\frac{3\pm\sqrt{5}}{2},\frac{5\pm\sqrt{5}}{2}
\right\},\\
\Spec_+(K_{1,3})&=\{1,1,4\}.
\end{aligned}
\]
Here each $\pm$ gives two eigenvalues. For these graphs,
the spectral formula for the excess reads
\[
\mathcal{E}_n(H)=
\sum_{\lambda\in\Spec_+(H)}\frac{\lambda}{n-\lambda}
-\frac{2|E(H)|}{n-2}.
\]

We give the calculation for $P_5$, the case with four positive
eigenvalues. If $x+y=s$ and $xy=t$, then
\[
\frac{x}{n-x}+\frac{y}{n-y}
=\frac{ns-2t}{n^2-ns+t}.
\]
The two pairs of eigenvalues of $P_5$ have $(s,t)=(3,1)$
and $(5,5)$, respectively. Hence
\[
\begin{aligned}
\mathcal{E}_n(P_5)
&=\frac{3n-2}{n^2-3n+1}
+\frac{5n-10}{n^2-5n+5}-\frac{8}{n-2}\\
&=\frac{2n(3n^2-12n+10)}
{(n-2)(n^2-5n+5)(n^2-3n+1)}.
\end{aligned}
\]
Substitution of the other four spectra gives the remaining
formulas.
\end{proof}

\begin{proposition}
\label{prop:nine-candidates}
Let $p\geq1$ and $n\geq\max\{5,2p\}$.
The deletion graphs with $p$ edges and $a(F)\leq3$, together
with their excesses, are given in the following table.
Rows with a negative coefficient of $K_2$ are omitted.
\[
\begin{array}{c|l|c}
a(F)& H_F &\mathcal{E}_n(H_F)\\ \hline
0&pK_2&0\\
1&P_3\cup(p-2)K_2&\delta_n\\
2&2P_3\cup(p-4)K_2&2\delta_n\\
2&P_4\cup(p-3)K_2&\alpha_n\\
3&K_3\cup(p-3)K_2&\gamma_n\\
3&3P_3\cup(p-6)K_2&3\delta_n\\
3&P_4\cup P_3\cup(p-5)K_2&\alpha_n+\delta_n\\
3&P_5\cup(p-4)K_2&\beta_n\\
3&K_{1,3}\cup(p-3)K_2&\kappa_n
\end{array}
\]
\end{proposition}

\begin{proof}
The list follows from Proposition
\ref{prop:small-interaction-classification}.
Every listed graph has at most $2p$ vertices and hence can be
embedded in $K_n$. Moreover, $p\leq n/2<n-1$, so deleting
$p$ edges leaves $K_n$ connected. The excesses follow from
Propositions \ref{prop:excess-additive} and
\ref{prop:basic-excesses}, since $\mathcal{E}_n(K_2)=0$.
\end{proof}

\begin{remark}
\label{rem:candidate-table-small-p}
The table also applies when $1\leq p\leq4$, after omitting
rows with negative coefficients of $K_2$.
For $p\leq3$, it includes every deletion graph with $p$
edges, since $a(F)\leq\binom{p}{2}\leq3$.
\end{remark}

\subsection{Ordering of the candidate values}
\label{subsec:ordering}

We compare the excesses in Proposition
\ref{prop:nine-candidates}.

\begin{proposition}
\label{prop:nine-ordering}
For every integer $n\geq5$,
\[
0<\delta_n<2\delta_n<\alpha_n<\gamma_n<3\delta_n
<\alpha_n+\delta_n<\beta_n<\kappa_n.
\]
\end{proposition}

\begin{proof}
Put $A_n=n^2-5n+5$, $B_n=n^2-4n+2$, and
$C_n=n^2-3n+1$. All three are positive for $n\geq5$.
Direct simplification gives
\[
\begin{aligned}
\alpha_n-2\delta_n
&=\frac{4n}{(n-1)(n-2)(n-3)B_n},\\
\gamma_n-\alpha_n
&=\frac{2(n^2-6n+6)}{(n-3)(n-2)B_n},\\
3\delta_n-\gamma_n
&=\frac{6}{(n-1)(n-2)(n-3)},\\
\beta_n-\alpha_n-\delta_n
&=\frac{2n(n-2)(2n^2-8n+5)}
{(n-3)(n-1)A_nB_nC_n},\\
\kappa_n-\beta_n
&=\frac{2n(3n^3-19n^2+38n-25)}
{(n-4)(n-2)(n-1)A_nC_n}.
\end{aligned}
\]
The numerators are positive: for $n\geq5$,
\[
\begin{aligned}
n^2-6n+6&=(n-3)^2-3>0,\\
2n^2-8n+5&=2(n-2)^2-3>0,\\
3n^3-19n^2+38n-25
&=(n-5)(3n^2-4n+18)+65>0.
\end{aligned}
\]

The last inequality follows from $n\geq5$ and
$3n^2-4n+18=3(n-\frac23)^2+\frac{50}{3}>0$.
Thus all five differences are positive.

Since $\delta_n>0$, we also have
$0<\delta_n<2\delta_n$; and $\alpha_n>2\delta_n$
implies $3\delta_n<\alpha_n+\delta_n$.
Together these inequalities establish the claimed order.
\end{proof}

\begin{corollary}
\label{cor:ordering-small-interaction}
Let $p\geq1$ and $n\geq\max\{5,2p\}$.
After omitting rows with negative coefficients of $K_2$
from Proposition \ref{prop:nine-candidates}, the Kirchhoff
indices of the corresponding graphs $K_n-F$ are strictly
increasing in the order shown in the table.
In particular, all nine rows occur when $p\geq6$.
\end{corollary}

\begin{proof}
For fixed $n$ and $p$, each Kirchhoff index is the sum of
the common term $M_{n,p}$ and the excess in the table.
The assertion follows from Proposition \ref{prop:nine-ordering}.
\end{proof}

\subsection{Exclusion of all remaining deletion graphs}
\label{subsec:exclusion}

It remains to exclude deletion graphs with interaction number
at least $4$.

\begin{proposition}
\label{prop:exclude-large-interaction}
Let $n\geq13$, and suppose that $K_n-F$ is connected.
If $a(F)\geq4$, then
$\mathcal{E}_n(H_F)>\kappa_n$.
\end{proposition}

\begin{proof}
By Lemma \ref{lem:interaction-lower-bound},
\[
\mathcal{E}_n(H_F)\geq\frac{2a(F)}{(n-2)^2}
\geq\frac{8}{(n-2)^2}.
\]
On the other hand,
\[
\begin{aligned}
\frac{8}{(n-2)^2}-\kappa_n
&=\frac{2(n^2-14n+16)}{(n-4)(n-2)^2(n-1)}\\
&=\frac{2((n-13)(n-1)+3)}
{(n-4)(n-2)^2(n-1)}>0
\end{aligned}
\]
for $n\geq13$. Hence
$\mathcal{E}_n(H_F)>\kappa_n$.
\end{proof}

\begin{remark}
The hypothesis $n\geq13$ comes from the uniform lower bound
in Lemma \ref{lem:interaction-lower-bound}; no claim of
optimality is made.
\end{remark}

\subsection{Proof of the main theorem}
\label{subsec:main-proof}

\begin{proof}[Proof of Theorem \ref{thm:main}]
Let $p\geq6$ and $n\geq\max\{13,2p\}$.
All nine deletion graphs in Proposition
\ref{prop:nine-candidates} have at most $2p$ vertices,
so they can be embedded in $K_n$. The corresponding graphs
$K_n-F$ are connected, since $p<n-1$.

Proposition \ref{prop:small-interaction-classification}
shows that these are exactly the deletion graphs with
$a(F)\leq3$, and Corollary \ref{cor:ordering-small-interaction}
orders their Kirchhoff indices strictly as stated in the theorem.
For every other deletion graph, $a(F)\geq4$, and
Proposition \ref{prop:exclude-large-interaction} gives
\[
\Kf(K_n-F)=M_{n,p}+\mathcal{E}_n(H_F)
>M_{n,p}+\kappa_n.
\]
The right-hand side is the ninth value in the list.
Thus no other deletion graph intervenes, and each of the
first nine values has the stated unique isomorphism type.
\end{proof}

The same formulas yield the gaps between consecutive values.

\begin{corollary}
\label{cor:stability-gaps}
Under the assumptions of Theorem \ref{thm:main}, let
$\Delta_i(n,p)=\mathcal{K}_{i+1}(n,p)-\mathcal{K}_i(n,p)$
for $1\leq i\leq8$. These gaps are independent of $p$.
Writing them as $\Delta_i(n)$, we have
\[
\begin{aligned}
\Delta_1(n)=\Delta_2(n)&=\delta_n,\\
\Delta_3(n)=\Delta_6(n)&=\alpha_n-2\delta_n,\\
\Delta_4(n)&=\gamma_n-\alpha_n,\\
\Delta_5(n)&=3\delta_n-\gamma_n,\\
\Delta_7(n)&=\beta_n-\alpha_n-\delta_n,\\
\Delta_8(n)&=\kappa_n-\beta_n.
\end{aligned}
\]
\end{corollary}

\begin{proof}
Each $\mathcal{K}_i(n,p)$ in Theorem \ref{thm:main}
has the form $M_{n,p}$ plus one of the excesses in
Proposition \ref{prop:nine-candidates}. The common term
$M_{n,p}$ cancels in each consecutive difference.
\end{proof}

\subsection{Global ordering without fixing the number of deleted edges}
\label{subsec:global-ordering}

We now allow the number of deleted edges to vary.
The first nine positions for $n\geq11$ were determined by
Das, Xu and Gutman \cite{DasXuGutman2012} and recalled by
Xu, Das and Zhang \cite{XuDasZhang2016}.
The results above give the ordering for $n\geq8$ and
identify the tenth position.

\begin{proposition}
\label{prop:small-p-ordering}
Let $n\geq8$. Among graphs obtained from $K_n$ by deleting
at most three edges, the order of increasing Kirchhoff index is
\[
\begin{aligned}
\Kf(K_n)&<\Kf(K_n-K_2)<\Kf(K_n-2K_2)\\
&<\Kf(K_n-P_3)<\Kf(K_n-3K_2)\\
&<\Kf(K_n-(P_3\cup K_2))<\Kf(K_n-P_4)\\
&<\Kf(K_n-K_3)<\Kf(K_n-K_{1,3}).
\end{aligned}
\]
\end{proposition}

\begin{proof}
For $p\leq3$, every deletion graph has
$a(F)\leq\binom{p}{2}\leq3$. Thus the table in
Proposition \ref{prop:nine-candidates} is exhaustive for
$p=1,2,3$, and Corollary
\ref{cor:ordering-small-interaction} gives the order
within each value of $p$.
Since $\Kf(K_n)=n-1<M_{n,1}<M_{n,2}$,
the first three values occur in the stated order.
To compare the last graph for $p=2$ with the first for
$p=3$, observe that
\[
\begin{aligned}
M_{n,3}-(M_{n,2}+\delta_n)
&=\frac{2(n^2-5n+3)}{(n-1)(n-2)(n-3)}>0
\end{aligned}
\]
for $n\geq8$. These comparisons give the stated order.
\end{proof}

\begin{proposition}
\label{prop:three-four-comparison}
For $n\geq8$,
$\Kf(K_n-K_{1,3})<\Kf(K_n-4K_2)$.
\end{proposition}

\begin{proof}
By Proposition \ref{prop:basic-excesses},
\[
\begin{aligned}
\Kf(K_n-4K_2)-\Kf(K_n-K_{1,3})
&=M_{n,4}-(M_{n,3}+\kappa_n)\\
&=\frac{2(n^2-8n+4)}{(n-4)(n-2)(n-1)}>0,
\end{aligned}
\]
since $n^2-8n+4=n(n-8)+4>0$ for $n\geq8$.
\end{proof}

\begin{proposition}
\label{prop:four-edge-minimum}
Let $n\geq8$ and $F\subseteq E(K_n)$ with $|F|=4$.
Then
\[
\Kf(K_n-F)\geq\Kf(K_n-4K_2),
\]
with equality if and only if $H_F\cong4K_2$.
\end{proposition}

\begin{proof}
Since $4<n-1$, the graph $K_n-F$ is connected.
The assertion follows from Theorem \ref{thm:stability}
and its equality condition, because
$M_{n,4}=\Kf(K_n-4K_2)$.
\end{proof}

\begin{proof}[Proof of Theorem \ref{thm:global}]
Let $G=K_n-F$ be a connected graph on $n\geq8$ vertices,
and put $p=|F|$.
For $p\leq3$, Proposition \ref{prop:small-p-ordering}
gives the first nine candidates in the order stated.
For $p=4$, Proposition \ref{prop:four-edge-minimum}
shows that the unique minimum is attained by $K_n-4K_2$.

If $p\geq5$, Theorem \ref{thm:stability} gives directly
\[
\Kf(G)\geq n-1+\frac{2p}{n-2}
>n-1+\frac{8}{n-2}
=\Kf(K_n-4K_2).
\]
Finally, Proposition \ref{prop:three-four-comparison}
places $K_n-4K_2$ strictly after $K_n-K_{1,3}$.
Hence $K_n-4K_2$ occupies the tenth position, and all
of the first ten values are distinct, as claimed.
\end{proof}

\section{Conclusion and future problems}
\label{sec:conclusion}

We have determined the first nine smallest Kirchhoff indices
of graphs $K_n-F$ with $|F|=p\geq6$ and
$n\geq\max\{13,2p\}$, together with the unique
isomorphism types of the corresponding deletion graphs.
The proof combines a classification of deletion graphs
with interaction number at most $3$ and a stability
lower bound that excludes all remaining cases.
The additivity of the excess over disjoint components
also shows that the gaps between consecutive values
depend only on $n$, not on $p$.

Without fixing the number of deleted edges, we have
determined the first ten smallest Kirchhoff indices
among connected graphs on $n\geq8$ vertices.
In particular, the tenth position is attained by
$K_n-4K_2$.
This extends the nine-position ordering established
for $n\geq11$ by Das, Xu and Gutman
\cite{DasXuGutman2012}, as recalled by
Xu, Das and Zhang \cite{XuDasZhang2016}.

Determining further positions for fixed $p$ requires
examining deletion graphs with interaction number
at least $4$, for which the classification becomes
more involved. Extending the global ordering also
requires comparisons between different numbers
of deleted edges.

The corresponding ranking problem for spanning-tree
counts has also been studied by Tamura and Palacios
\cite{TamuraPalacios2026}. Their results determine
the nine largest spanning-tree counts for fixed
$p\geq6$ and $n\geq2p$, using a stability estimate
for the edge-defect spectrum.


\end{document}